\documentclass[12pt,a4paper]{elsarticle}
\usepackage[utf8]{inputenc}
\usepackage[T1]{fontenc}
\usepackage[width=17.00cm, height=22.00cm]{geometry}
\usepackage{graphicx}
\usepackage{amssymb}
\usepackage{graphicx}
\usepackage{hyperref}
\usepackage{mathtools}
\usepackage{amsthm}
\usepackage{nameref}
\usepackage{thmtools}
\usepackage{xcolor}
\usepackage{soul}
\usepackage{tcolorbox}
\usepackage{enumitem}

\definecolor{my}{RGB}{255,255,0}
\newtheorem{thm}{Theorem}[section]
\newtheorem{definition}[thm]{Definition}
\newtheorem{lemma}[thm]{Lemma}

\newtheorem{proposition}[thm]{Proposition}

\journal{****}

\begin{document}
	\begin{frontmatter}
		
		
		
		\title{\bf Explicit Bases for All Free Cones over Linial--Shi Intermediate Arrangements of Type $A_{\ell-1}$} 
		
		
		\author[1]{Ruimei Gao\corref{Corresponding author}}
		\cortext[Corresponding author]{Corresponding author.}
		\ead{gaorm135@nenu.edu.cn}
		\author{Suzhen Liao} 
		\author[1]{Xiaotian Pan}
		\address{{School of Mathematics and Statistics}, {Changchun University of Science and Technology}, 
			{130022},
			{Changchun},
			{China}}
		
		\begin{abstract}
Wang and Jiang classified the free cones over arrangements between the Linial and Shi arrangements of type $A_{\ell-1}$, but explicit bases of their logarithmic derivation modules were known only in special cases. We construct explicit homogeneous bases for all these free cones using a unified discrete-integral method. We show that the homogenized vector fields, together with the translation derivation, form a basis with degrees matching the exponents. At the Shi boundary, our construction recovers the Bernoulli basis of Suyama and Terao. After essentialization, we characterize uniqueness under simple-root divisibility by basis degrees and explicitly describe nonunique cases.		
		
\end{abstract}

		
	\end{frontmatter}
	\footnotetext[1]{Supported by the Jilin Provincial Natural Science
		Foundation (Grant No.~YDZJ202501ZYTS621).}
	
		
		
		
		\section{Introduction}\label{sec-Introduction}

	Let $V$ be an $\ell$-dimensional vector space over a field
	$\mathbb K$ of characteristic zero, where $\ell\geq3$, and let
	$\{x_1,\ldots,x_\ell\}$ be a basis of the dual space $V^*$.
	A hyperplane arrangement $\mathcal A$ in $V$ is a finite collection
	of affine hyperplanes. It is called central if every hyperplane in
	$\mathcal A$ contains the origin. We refer to Orlik and Terao~\cite{OT1992} for the
	general theory of hyperplane arrangements.
	
	Let $\mathcal A$ be an affine arrangement in $V$. For each
	$H\in\mathcal A$, choose a nonzero linear form $\alpha_H\in V^*$ and
	$b_H\in\mathbb{K}$ such that
	$
	H
	=
	\{x\in V\mid \alpha_H(x)=b_H\}.
	$
	Set $U:=V\oplus\mathbb{K}$, and let $z\in U^*$ denote the coordinate
	function on the second component. The cone over $\mathcal A$ is the
	central arrangement in $U$ defined by
	$$
	\mathbf{c}(\mathcal A)
	:=
	\{z=0\}
	\cup
	\bigl\{
	\alpha_H-b_Hz=0
	\mid
	H\in\mathcal A
	\bigr\}.
	$$
	
	In the standard nonessential realization of type $A_{\ell-1}$, the
	braid, Linial, and Shi arrangements are defined, respectively, by
	\begin{align*}
		\operatorname{Braid}(\ell)
		&:=
		\bigl\{
		x_i-x_j=0
		\mid
		1\leq i<j\leq\ell
		\bigr\},
		\\
		\operatorname{Lin}(\ell)
		&:=
		\bigl\{
		x_i-x_j=1
		\mid
		1\leq i<j\leq\ell
		\bigr\},
		\\
		\operatorname{Shi}(\ell)
		&:=
		\bigl\{
		x_i-x_j=k
		\mid
		1\leq i<j\leq\ell,\ k\in\{0,1\}
		\bigr\}.
	\end{align*}
	Thus,
	$$
	\operatorname{Shi}(\ell)
	=
	\operatorname{Braid}(\ell)
	\sqcup
	\operatorname{Lin}(\ell).
	$$

	The braid arrangement is the Coxeter arrangement of type
	$A_{\ell-1}$, while the Linial and Shi arrangements are two of its
	most important affine deformations. Their characteristic polynomials and related combinatorial
	structures have been studied extensively; see, for example,
	\cite{Athanasiadis1996,AL1999,P2000,Stanley1996}.
	
	The Shi arrangement was introduced by Shi in connection with
	Kazhdan--Lusztig cells in affine Weyl groups~\cite{Shi1986}. Although the freeness and exponents of its cone are well understood,
	constructing explicit bases for the corresponding logarithmic
	derivation module is considerably more delicate. Suyama and Terao obtained a Bernoulli-polynomial basis for the cone
	over the Shi arrangement of type $A_{\ell-1}$~\cite{ST2012}, and explicit bases were later
	constructed for the classical types $B_\ell$, $C_\ell$, and
	$D_\ell$, as well as for several extended Shi and Catalan
	arrangements~\cite{AS2018,GPT2012,GS2026,Suyama2015,SY2021}.
	Related integral formulas for logarithmic derivations were developed
	in~\cite{FWY2024}. Nevertheless, explicit basis constructions remain
	available only for relatively special families.

	Athanasiadis~\cite{Athanasiadis1998} classified the free cones over
	arrangements lying between the braid and Shi arrangements. Since the
	Shi arrangement is the disjoint union of the braid and Linial
	arrangements, his result naturally suggests the complementary problem
	of classifying the free cones over arrangements lying between the
	Linial and Shi arrangements. Motivated by this perspective, Wang and
	Jiang~\cite{WJ2022} studied this problem.
	
	For a graph $G$ on $[\ell]:=\{1,2,\ldots,\ell\}$, they defined
	$$
	\operatorname{Shi}(G)
	:=
	\operatorname{Lin}(\ell)
	\cup
	\bigl\{
	x_i-x_j=0
	\mid
	\{i,j\}\in E(G)
	\bigr\}.
	$$
	It follows that
	$$
	\operatorname{Lin}(\ell)
	\subseteq
	\operatorname{Shi}(G)
	\subseteq
	\operatorname{Shi}(\ell).
	$$
	
	For $1\leq i\leq j\leq\ell$, write
	$[i,j]:=\{i,i+1,\ldots,j\}$, and, for each
	$I\subseteq[\ell]$, let $K_I$ denote the complete graph on $I$.
	Wang and Jiang obtained the following complete characterization.
	
	\begin{thm}[Wang--Jiang
		{\cite[Theorem~3]{WJ2022}}]
		\label{thm:Wang-Jiang}
		Let $G$ be a graph on $[\ell]$, and let $G_I$ denote the subgraph of
		$G$ induced by $I\subseteq[\ell]$. Set
		$$
		p
		:=
		\max\bigl\{
		k\in[\ell]
		\mid
		G_{[1,k]}\text{ is complete}
		\bigr\}
		$$
		and
		$$
		q
		:=
		\min\bigl\{
		k\in[\ell]
		\mid
		G_{[k,\ell]}\text{ is complete}
		\bigr\}.
		$$
		Then $\mathbf c(\operatorname{Shi}(G))$ is free if and only if
		$$
		E(G)
		=
		E\bigl(K_{[1,p]}\bigr)
		\cup
		E\bigl(K_{[q,\ell]}\bigr)
		\cup
		E\bigl(K_{[2,\ell-1]}\bigr)
		$$
		and $q\leq p+1$. In this case,
		$$
		\exp\bigl(\mathbf c(\operatorname{Shi}(G))\bigr)
		=
		\begin{cases}
			\bigl(
			0,1,
			(\ell-1)^{\ell+q-p-2},
			\ell^{p-q+1}
			\bigr),
			&
			p<\ell\text{ and }q>1,
			\\[3pt]
			\bigl(0,1,\ell^{\ell-1}\bigr),
			&
			p=\ell\text{ or }q=1.
		\end{cases}
		$$
		Here, $d^m$ means that the exponent $d$ occurs with multiplicity $m$.
	\end{thm}
	
	To parametrize all the arrangements in
	Theorem~\ref{thm:Wang-Jiang}, let $p$ and $q$ satisfy
	$1\leq p,q\leq\ell$ and $q\leq p+1$. Define $G[p,q]$ to be the graph
	on $[\ell]$ with edge set
	$$
	E\bigl(G[p,q]\bigr)
	:=
	E\bigl(K_{[1,p]}\bigr)
	\cup
	E\bigl(K_{[q,\ell]}\bigr)
	\cup
	E\bigl(K_{[2,\ell-1]}\bigr),
	$$
	and set
	$$
	\mathcal A[p,q]
	:=
	\mathbf c\bigl(\operatorname{Shi}(G[p,q])\bigr).
	$$
	Every free cone in the Wang--Jiang classification is represented by
	$\mathcal A[p,q]$ for some such pair $(p,q)$. Moreover, if
	$p=\ell$ or $q=1$, then
	$\mathcal A[p,q]=\mathbf c(\operatorname{Shi}(\ell))$.
	Thus, all boundary pairs satisfying $p=\ell$ or $q=1$ represent the
	same Shi arrangement. We use $(\ell,1)$ as its canonical
	representative and otherwise assume that
	$2\leq q\leq p+1\leq\ell$.
	
	Although Theorem~\ref{thm:Wang-Jiang} classifies all free cones in
	this family and determines their exponents, explicit bases were
	previously known only for two special subfamilies
	\cite{GJ2025,JG2024}. A uniform basis construction for the full
	two-parameter family $\mathcal A[p,q]$ was therefore still missing.

	In this paper, we use discrete integration to construct
	explicit homogeneous bases for all admissible arrangements
	$\mathcal{A}[p,q]$ (Theorem~\ref{thm:basis-Apq}).
	The degrees of the resulting basis elements agree with
	the exponents in Theorem~\ref{thm:Wang-Jiang}, and, in the Shi boundary
	case, the construction specializes to the Bernoulli basis
	of Suyama and Terao~\cite{ST2012}.
Motivated by the simple-root basis minus (SRB$^-$) of
	Abe and Terao~\cite{AT2015}, we also examine simple-root
	divisibility after essentialization.  A concise degree criterion
	classifies when the resulting basis elements are unique up to
	scalar multiples and describes the nonunique cases
	(Proposition~\ref{prop:sr-uniqueness}).

The remainder of this paper is organized as follows. Section~\ref{sec:Preliminaries} reviews the necessary preliminaries on logarithmic derivations, homogenization, and discrete integration. In Section~\ref{sec:unified-construction}, we construct explicit homogeneous bases for all admissible arrangements $\mathcal A[p,q]$ and show that our construction recovers the Bernoulli basis of Suyama and Terao in the Shi boundary case. Section~ \ref{sec:essentialization} studies the essentialized bases and establishes a degree criterion for uniqueness under simple-root divisibility.

\section{Preliminaries}\label{sec:Preliminaries}
\subsection{Logarithmic derivations and freeness}

We denote
$
S
:=
\operatorname{Sym}(V^*)
\simeq
\mathbb{K}[x_1,\ldots,x_\ell],
$
and write
$
\partial_i
:=
\frac{\partial}{\partial x_i},
1\leq i\leq\ell.
$
The $S$-module of $\mathbb{K}$-linear derivations of $S$ is
$
\operatorname{Der}(S)
=
\bigoplus_{i=1}^{\ell}S\partial_i.
$

Let $\mathcal A$ be a central arrangement. For each $H\in\mathcal A$,
choose a nonzero defining linear form $\alpha_H\in V^*$ such that
$
H=\ker(\alpha_H).
$
The defining polynomial of $\mathcal A$ is
$
Q(\mathcal A)
:=
\prod_{H\in\mathcal A}\alpha_H.
$
It is determined up to multiplication by a nonzero scalar in
$\mathbb K$.

The module of logarithmic derivations of $\mathcal A$ is defined by
$$
D(\mathcal A)
:=
\left\{
\theta\in\operatorname{Der}(S)
\ \middle|\
\theta(\alpha_H)\in\alpha_HS
\text{ for every }H\in\mathcal A
\right\}.
$$

A derivation
$
\theta
=
\sum_{i=1}^{\ell}f_i\partial_i
$
is homogeneous of polynomial degree $d$ if every nonzero coefficient
$f_i$ is homogeneous of degree $d$. In this case, we write
$
\operatorname{pdeg}\theta=d.
$

The arrangement $\mathcal A$ is called free if $D(\mathcal A)$ is a
free $S$-module. If $\mathcal A$ is free and
$
\theta_1,\ldots,\theta_\ell
$
form a homogeneous $S$-basis of $D(\mathcal A)$, then the integers
$
\operatorname{pdeg}\theta_1,\ldots,
\operatorname{pdeg}\theta_\ell
$
are called the exponents of $\mathcal A$, and we write
$$
\exp(\mathcal A)
=
\bigl(
\operatorname{pdeg}\theta_1,\ldots,
\operatorname{pdeg}\theta_\ell
\bigr),
$$
up to permutation.

We will use the following form of Saito's criterion.

\begin{thm}[Saito's criterion {\cite{Saito1980}}]
	\label{thm:Saito}
	Let $\mathcal A$ be a central arrangement, and let
	$\theta_1,\ldots,\theta_\ell\in D(\mathcal A)$ be homogeneous
	derivations. Then the following conditions are equivalent:
	\begin{enumerate}[label=(\arabic*)]
		\item The derivations $\theta_1,\ldots,\theta_\ell$ are linearly
		independent over $S$ and satisfy
		$
		\sum_{i=1}^{\ell}\operatorname{pdeg}\theta_i
		=
		|\mathcal A|.
		$
		
		\item The derivations $\theta_1,\ldots,\theta_\ell$ form an
		$S$-basis of $D(\mathcal A)$.
	\end{enumerate}
\end{thm}

\subsection{Homogenization and logarithmic derivations of cones}

Retaining the notation introduced in Section~\ref{sec-Introduction}, set
$
S_z
:=
\operatorname{Sym}(U^*)
\simeq
\mathbb{K}[x_1,\ldots,x_\ell,z],
$
and write
$
\partial_z
:=
\frac{\partial}{\partial z}.
$

Let $f(x_1,\ldots,x_\ell)$ be a nonzero polynomial of degree $d$. Its
homogenization with respect to $z$ is defined by
$$
\widetilde{f}(x_1,\ldots,x_\ell,z)
:=
z^d
f\left(
\frac{x_1}{z},\ldots,\frac{x_\ell}{z}
\right).
$$

Let
$
\theta
=
\sum_{i=1}^{\ell}
f_i(x_1,\ldots,x_\ell)\partial_i
$
be a nonzero polynomial vector field, and set
$
h
:=
\max\{\deg f_i\mid f_i\neq0\}.
$
The homogenization of $\theta$ is defined by
$$
\widetilde{\theta}
:=
\sum_{i=1}^{\ell}
z^h
f_i\left(
\frac{x_1}{z},\ldots,\frac{x_\ell}{z}
\right)
\partial_i.
$$

For an affine arrangement $\mathcal A$ in $V$, define
$$
D_0\bigl(\mathbf{c}(\mathcal A)\bigr)
:=
\left\{
\theta\in D\bigl(\mathbf{c}(\mathcal A)\bigr)
\ \middle|\
\theta(z)=0
\right\}.
$$
Since $\theta(z)$ is divisible by $z$ for every
$\theta\in D\bigl(\mathbf{c}(\mathcal A)\bigr)$, we have
$
D\bigl(\mathbf{c}(\mathcal A)\bigr)
=
S_z\theta_E
\oplus
D_0\bigl(\mathbf{c}(\mathcal A)\bigr),
$
where
$
\theta_E
:=
z\frac{\partial}{\partial z}
+
\sum_{i=1}^{\ell}
x_i\frac{\partial}{\partial x_i}
$
is the Euler derivation. 
Consequently, an $S_z$-basis of $D_0\bigl(\mathbf{c}(\mathcal A)\bigr)$, together
with $\theta_E$, forms an $S_z$-basis of
$D\bigl(\mathbf{c}(\mathcal A)\bigr)$.

\subsection{Discrete integration and Bernoulli polynomials}

In this subsection, we only consider polynomial functions. Following~\cite{SY2021}, we define the forward difference operator by
$
\Delta F(t)
:=
F(t+1)-F(t).
$
If
$
\Delta F(t)=f(t),
$
then $F(t)$ is called an antidifference, or an indefinite sum, of
$f(t)$, and we write
$
F(t)
=
\sum f(t)\,\Delta t.
$
An indefinite sum is determined only up to an additive constant. The
corresponding definite sum is defined by
$$
\sum_a^b f(t)\,\Delta t
:=
F(b)-F(a),
$$
which is independent of the choice of $F$. If
$
b-a\in\mathbb Z_{>0},
$
then
$$
\sum_a^b f(t)\,\Delta t
=
f(a)+f(a+1)+\cdots+f(b-1).
$$

Let $B_r(t)$ denote the $r$-th Bernoulli polynomial,
and let
$
B_r:=B_r(0)
$
denote the $r$-th Bernoulli number. The Bernoulli polynomials satisfy
$$
B_{r+1}(t+1)-B_{r+1}(t)
=
(r+1)t^r.
$$
Hence,
$
\sum t^r\,\Delta t
=
\frac{B_{r+1}(t)}{r+1}
$
is an indefinite sum of $t^r$. More generally, if
$
f(t)
=
\sum_{r=0}^{N}a_rt^r,
$
then an indefinite sum of $f(t)$ is given by
$
\sum f(t)\,\Delta t
=
\sum_{r=0}^{N}
a_r\frac{B_{r+1}(t)}{r+1}.
$

For $(m,n)\in\mathbb Z_{\geq0}^2$, let $B_{m,n}(x)$ denote the
polynomial introduced by Suyama and Terao~\cite{ST2012}, characterized
by
$$
\begin{aligned}
	B_{m,n}(x+1)-B_{m,n}(x)
	&=
	(x+1)^m x^n,\\
	B_{m,n}(0)
	&=
	0.
\end{aligned}
$$
The normalization condition determines $B_{m,n}(x)$ uniquely.
Expanding $(x+1)^m x^n$ and applying the preceding antidifference
formula gives
$$
B_{m,n}(x)
=
\sum_{j=0}^{m}
\frac{1}{n+j+1}
\binom{m}{j}
\bigl(
B_{n+j+1}(x)-B_{n+j+1}
\bigr).
$$

Since $\deg B_{m,n}=m+n+1$, we denote its homogenization by
$$
\overline{B}_{m,n}(x,z)
:=
z^{m+n+1}
B_{m,n}\left(\frac{x}{z}\right).
$$
\section{A unified construction of explicit bases for
	$\mathcal A[p,q]$}\label{sec:unified-construction}
\subsection{The discrete-integral construction}

In this section, we construct an explicit homogeneous basis for
$
D_0\bigl(\mathcal A[p,q]\bigr).
$
Among the admissible parameter pairs, all pairs satisfying
$p=\ell$ or $q=1$ define the same cone over the Shi arrangement.
We choose $(\ell,1)$ as the canonical representative of this boundary
case. Accordingly, throughout this section, we assume that either
$
(p,q)=(\ell,1),
$
or
$
2\leq q\leq p+1\leq\ell.
$

For integers $1\le a\le\ell+1$ and
$0\le b\le\ell$, write
\[
\Lambda_a^b(t):=
\prod_{r=a}^{b}(x_r-t-1),
\]
where an empty product is understood to be $1$.
For $1\le c\le\ell-1$, set
\[
\lambda_c:=x_c-x_{c+1}-1.
\]

\begin{definition}\label{unified-construction}
	For $1\le j\le \ell-1$, set
	\[
	a_j:=1+\mathbf{1}_{\{j>p\}},
	\qquad
	b_j:=\ell-1+\mathbf{1}_{\{j\ge q-1\}},
	\]
	where $\mathbf{1}_{\{P\}}$ denotes the indicator
	of the condition $P$. Define
	\[
	R_j(t):=
	\begin{cases}
		\Lambda_2^{\ell-1}(t), & j=p,\\[2mm]
		\lambda_j\Lambda_{a_j}^{j-1}(t)
		\Lambda_{j+2}^{b_j}(t-1), & j\ne p.
	\end{cases}
	\]
	
	For $1\le i\le\ell$, define
	\[
	\nu_{j,i}:=
	x_i
	-\mathbf{1}_{\{j\ge p\}}\mathbf{1}_{\{i=1\}}
	+\mathbf{1}_{\{j\le q-2\}}\mathbf{1}_{\{i=\ell\}}.
	\]
	
	Finally, set
	\[
	\varphi_j:=
	\sum_{i=1}^{\ell}
	\left(
	\sum_0^{\nu_{j,i}} R_j(t)\,\Delta t
	\right)\partial_i,
	\qquad 1\le j\le\ell-1.
	\]
\end{definition}

Thus, the integration endpoints differ from $x_i$
only for $i=1$ or $i=\ell$.
In particular, when $(p,q)=(\ell,1)$,
we have $\nu_{j,i}=x_i$ for all $j$ and $i$,
and the case $j=p$ does not occur.

\subsection{Proof of the basis theorem}
Define the translation derivation by
$
\theta_0
:=
\sum_{i=1}^{\ell}\partial_i,
$
viewed as an element of $\operatorname{Der}(S_z)$ with no
$\partial_z$ component. Our goal is to prove that the homogeneous
derivations
$
\theta_0,
\widetilde{\varphi}_1,
\ldots,
\widetilde{\varphi}_{\ell-1}
$
form an $S_z$-basis of
$
D_0\bigl(\mathcal A[p,q]\bigr).
$
We first establish that these derivations belong to
$D_0\bigl(\mathcal A[p,q]\bigr)$ and then prove their
$S_z$-linear independence.
\begin{proposition}\label{prop:membership-Apq}
	The derivations
	$
	\theta_0,
	\widetilde{\varphi}_1,
	\ldots,
	\widetilde{\varphi}_{\ell-1}
	$
	belong to
	$
	D_0\bigl(\mathcal A[p,q]\bigr).
	$
\end{proposition}

\begin{proof}
	Since $\theta_0(z)=0$ and $\theta_0$ annihilates every defining
	linear form of $\mathcal A[p,q]$, we have
	$\theta_0\in D_0(\mathcal A[p,q])$.
	
	Fix $1\le j\le\ell-1$, and set
	\[
	F_j(u):=\sum_0^u R_j(t)\,\Delta t.
	\]
	Then $F_j(u+1)-F_j(u)=R_j(u)$ and
	$\varphi_j=\sum_{i=1}^{\ell}F_j(\nu_{j,i})\partial_i$.
	Write
	\[
	\alpha_j:=\mathbf{1}_{\{j\ge p\}},\qquad
	\beta_j:=\mathbf{1}_{\{j\le q-2\}}.
	\]
	Since $q\le p+1$, we have $\alpha_j\beta_j=0$. Moreover,
	for $j\ne p$,
	\[
	a_j=1+\alpha_j,\qquad b_j=\ell-\beta_j.
	\]
	
	We shall use the following consequence of the difference equation:
	if $u-v\equiv s\pmod L$, where $s\in\{-1,0,1\}$ and $L$
	is a linear polynomial, then
	\begin{equation}\label{eq:unified-prop33-difference}
		F_j(u)-F_j(v)\equiv
		\begin{cases}
			-R_j(v-1),&s=-1,\\
			0,&s=0,\\
			R_j(v),&s=1
		\end{cases}
		\pmod{L}.
	\end{equation}
	Indeed, $F_j$ is a polynomial and hence
	$F_j(u)\equiv F_j(v+s)\pmod L$.
	
	First, consider $L_{ab}:=x_a-x_b-1$, where $1\le a<b\le\ell$.
	By the definition of $\nu_{j,i}$,
	\[
	\nu_{j,a}-\nu_{j,b}
	\equiv 1-\alpha_j\mathbf{1}_{\{a=1\}}
	-\beta_j\mathbf{1}_{\{b=\ell\}}
	\pmod{L_{ab}}.
	\]
	The right-hand side is either $0$ or $1$.
	In the first case, \eqref{eq:unified-prop33-difference} gives
	$\varphi_j(L_{ab})\equiv0\pmod{L_{ab}}$.
	In the second case, $\nu_{j,b}=x_b$ and therefore
	\[
	\varphi_j(L_{ab})\equiv R_j(x_b)\pmod{L_{ab}}.
	\]
	If $j=p$, then $\alpha_j=1$, so $a\ne1$.
	Thus $2\le a\le\ell-1$, and the factor indexed by $r=a$ in
	\[
	R_p(t)=\prod_{r=2}^{\ell-1}(x_r-t-1)
	\]
	shows that $L_{ab}\mid R_p(x_b)$.
	
	If $j\ne p$, the condition that the endpoint difference is $1$
	implies $a\ge a_j$ and $b\le b_j$.
	Using
	\[
	R_j(t)=\lambda_j
	\prod_{r=a_j}^{j-1}(x_r-t-1)
	\prod_{r=j+2}^{b_j}(x_r-t),
	\]
	we obtain $L_{ab}\mid R_j(x_b)$ as follows.
	If $a\le j-1$, the first product contains the factor
	$x_a-x_b-1=L_{ab}$.
	If $b\ge j+2$, the second product vanishes at $t=x_b$.
	The only remaining case is $(a,b)=(j,j+1)$,
	when $\lambda_j=L_{ab}$.
	Hence $\varphi_j$ is logarithmic along every hyperplane
	$x_a-x_b=1$.
	
	Next, let $\{c,d\}\in E(G[p,q])$ with $c<d$, and put
	$L_{cd}:=x_c-x_d$. We have
	\[
	\nu_{j,c}-\nu_{j,d}
	\equiv -\alpha_j\mathbf{1}_{\{c=1\}}
	-\beta_j\mathbf{1}_{\{d=\ell\}}
	\pmod{L_{cd}}.
	\]
	This is either $0$ or $-1$. The zero case is immediate
	from \eqref{eq:unified-prop33-difference}.
	In the remaining case, one of the following occurs.
	
	If $\alpha_j=1$ and $c=1$, then $j\ge p$ and the edge
	condition gives $2\le d\le p$.
	Since $\nu_{j,d}=x_d$, we have
	\[
	\varphi_j(L_{1d})\equiv-R_j(x_d-1)\pmod{L_{1d}}.
	\]
	For $j=p$, the product defining $R_p(x_d-1)$ contains
	the zero factor $x_d-x_d$.
	For $j>p$, the factor indexed by $r=d$ in
	$\prod_{r=2}^{j-1}(x_r-t-1)$ vanishes at $t=x_d-1$,
	since $d\le p<j$.
	Thus $R_j(x_d-1)=0$ in either case.
	
	If $\beta_j=1$ and $d=\ell$, then $j\le q-2$ and the
	edge condition gives $q\le c\le\ell-1$.
	Since $\nu_{j,\ell}=x_\ell+1$,
	\[
	\varphi_j(L_{c\ell})\equiv-R_j(x_\ell)\pmod{L_{c\ell}}.
	\]
	Here $j+2\le q\le c\le\ell-1=b_j$,
	so the factor indexed by $r=c$ in
	$\prod_{r=j+2}^{b_j}(x_r-t)$ is $x_c-x_\ell$
	at $t=x_\ell$. Therefore
	$R_j(x_\ell)\equiv0\pmod{L_{c\ell}}$.
	
	We have proved that $\varphi_j$ is logarithmic along every
	hyperplane of $\operatorname{Shi}(G[p,q])$.
	Homogenization preserves these divisibility conditions,
	and $\widetilde\varphi_j(z)=0$. Consequently,
	\[
	\widetilde\varphi_j\in D_0(\mathcal A[p,q]),
	\qquad 1\le j\le\ell-1,
	\]
	as required.
\end{proof}
We next prove their linear independence. For this purpose, we use the
following result of Suyama and Yoshinaga.

\begin{lemma}[Suyama--Yoshinaga
	{\cite[Proposition~3.2]{SY2021}}]
	\label{lem:highest-degree-term}
	Let
	$$
	f(x_1,\ldots,x_\ell,t)
	\in
	\mathbb K[x_1,\ldots,x_\ell,t]
	$$
	be a nonzero homogeneous polynomial of total degree
	$d\in\mathbb Z_{\geq0}$, and define
	$$
	F(u_1,u_2,x_1,\ldots,x_\ell)
	:=
	\sum_{u_1}^{u_2}
	f(x_1,\ldots,x_\ell,t)\,\Delta t.
	$$
	Then $F$ is a polynomial in
	$
	u_1,u_2,x_1,\ldots,x_\ell
	$
	of total degree $d+1$, although it need not be homogeneous. If
	$F_{d+1}$ denotes the homogeneous component of $F$ of total degree
	$d+1$, then
	$$
	F_{d+1}(u_1,u_2,x_1,\ldots,x_\ell)
	=
	\int_{u_1}^{u_2}
	f(x_1,\ldots,x_\ell,t)\,\mathrm{d}t.
	$$
\end{lemma}

\begin{proposition}\label{prop:varphi-linearly-independent}
	The homogeneous derivations
	$
	\theta_0,
	\widetilde{\varphi}_1,
	\ldots,
	\widetilde{\varphi}_{\ell-1}
	$
	are linearly independent over $S_z$.
\end{proposition}

\begin{proof}
	Regard $R_j(t)$ as a polynomial in
	$x_1,\ldots,x_\ell,t$, and let $\widetilde{R}_j(t,z)$ denote its
	homogenization with respect to $z$ in all these variables. For
	$1\leq j\leq\ell-1$, set
	$$
	Q_j(t)
	:=
	\left.\widetilde{R}_j(t,z)\right|_{z=0}.
	$$
	Thus, $Q_j(t)$ is the highest-degree homogeneous component of
	$R_j(t)$. By Definition~\ref{unified-construction},
	
	\[
	Q_j(t)=
	\begin{cases}
		\displaystyle
		\prod_{r=2}^{\ell-1}(x_r-t),
		& j=p,\\[3mm]
		\displaystyle
		(x_j-x_{j+1})
		\prod_{r=a_j}^{j-1}(x_r-t)
		\prod_{r=j+2}^{b_j}(x_r-t),
		& j\ne p.
	\end{cases}
	\]
	
	The first case is absent when $(p,q)=(\ell,1)$. Since each $Q_j(t)$
	has degree at most $\ell-2$ in $t$, write
	$
	Q_j(t)
	=
	\sum_{r=0}^{\ell-2}c_{rj}t^r,
	$
	where $c_{rj}\in S$, and set
	$$
	C
	:=
	\left(c_{rj}\right)_{
		\substack{
			0\leq r\leq\ell-2\\
			1\leq j\leq\ell-1
	}}.
	$$
	
	By Lemma~\ref{lem:highest-degree-term}, all constant shifts in the
	upper limits $\nu_{j,i}$ disappear upon taking the highest-degree
	homogeneous components. Hence,
	$$
	\phi_j
	:=
	\left.\widetilde{\varphi}_j\right|_{z=0}
	=
	\sum_{i=1}^{\ell}
	\left\{
	\int_0^{x_i}Q_j(t)\,\mathrm dt
	\right\}
	\partial_i.
	$$
	Consequently,
	$$
	\phi_j(x_i)
	=
	\int_0^{x_i}Q_j(t)\,\mathrm dt
	=
	\sum_{r=0}^{\ell-2}
	\frac{c_{rj}}{r+1}x_i^{r+1},
	$$
	for $1\leq i\leq\ell$ and $1\leq j\leq\ell-1$.
	
	Let
	$
	\mathrm{M}\left(\theta_0,{{\phi }_{1}},\ldots,{{\phi }_{\ell -1}} \right)
	$
	denote the coefficient matrix. Factoring this matrix into a Vandermonde matrix
	and a coefficient matrix yields
	$$
	\det\mathrm{M}\left(\theta_0,{{\phi }_{1}},\ldots,{{\phi }_{\ell -1}} \right)
	=
	\frac{1}{(\ell-1)!}
	\prod_{1\leq a<b\leq\ell}(x_b-x_a)\det C.
	$$
	
	It remains to prove that $\det C\neq0$. Consider the evaluation
	matrix
	$$
	Y
	:=
	\left(Q_j(x_m)\right)_{
		\substack{
			2\leq m\leq\ell\\
			1\leq j\leq\ell-1
	}}.
	$$
	Since
	$
	Q_j(x_m)
	=
	\sum_{r=0}^{\ell-2}c_{rj}x_m^r,
	$
	we have
	$$
	\det Y
	=
	\prod_{2\leq c<d\leq\ell}(x_d-x_c)\det C.
	$$
	
	Suppose first that
	$
	2\leq q\leq p+1\leq\ell.
	$
	In this case $p\leq\ell-1$, and
	$
	Q_p(x_m)=0$
	for $2\leq m\leq\ell-1$.
	Moreover, for $j\neq p$,
	$
	Q_j(x_m)=0
	$
	whenever
	$
	2\leq m\leq\ell-1$
	and 
	$m\notin\{j,j+1\}$.
	Expanding $\det Y$ along its $p$-th column, and then using the
	resulting bidiagonal structure, we obtain
	$$
	\det Y
	=
	\pm
	Q_p(x_\ell)
	\prod_{j=1}^{p-1}Q_j(x_{j+1})
	\prod_{j=p+1}^{\ell-1}Q_j(x_j).
	$$
	Every factor on the right-hand side is a nonzero polynomial.
	Therefore,
	$
	\det Y\neq0.
	$
	
	Now suppose that
	$
	(p,q)=(\ell,1).
	$
	Then
	$
	a_j=1,
	b_j=\ell,
	$
	and hence
	$
	Q_j(x_m)=0$
	for 
	$2\leq m\leq\ell$,
	$m\notin\{j,j+1\}$.
	Thus, the evaluation matrix has a unique nonzero term in its
	determinant expansion, namely,
	$$
	\det Y
	=
	\prod_{j=1}^{\ell-1}Q_j(x_{j+1})
	\neq0.
	$$
	
	In either case, $\det Y\neq0$, and therefore
	$
	\det C\neq0.
	$
	It follows that
	$$
	\det\mathrm{M}\left(\theta_0,{{\phi }_{1}},\ldots,{{\phi }_{\ell -1}} \right)
	\neq0.
	$$
	
	The coefficient matrix of
	$
	\theta_0,
	\widetilde{\varphi}_1,
	\ldots,
	\widetilde{\varphi}_{\ell-1}
	$
	specializes at $z=0$ to
	$
	\mathrm{M}\left(\theta_0,{{\phi }_{1}},\ldots,{{\phi }_{\ell -1}} \right).
	$
	Since the determinant of this specialization is nonzero, the
	determinant of the original coefficient matrix is also nonzero.
	Therefore,
	$
	\theta_0,
	\widetilde{\varphi}_1,
	\ldots,
	\widetilde{\varphi}_{\ell-1}
	$
	are linearly independent over $S_z$.
\end{proof}

We are now ready to prove the main result of this section.
\begin{thm}\label{thm:basis-Apq}
	The homogeneous derivations
	$
	\theta_0,
	\widetilde{\varphi}_1,
	\ldots,
	\widetilde{\varphi}_{\ell-1}
	$
	form an $S_z$-basis of
	$
	D_0\bigl(\mathcal A[p,q]\bigr).
	$
\end{thm}

\begin{proof}
	Suppose first that
	$$
	2\leq q\leq p+1\leq\ell.
	$$
	By Definition~\ref{unified-construction},
	$$
	\operatorname{pdeg}\widetilde{\varphi}_j
	=
	\begin{cases}
		\ell-1,
		& 1\leq j\leq q-2
		\text{ or }
		p\leq j\leq\ell-1,\\[4pt]
		\ell,
		& q-1\leq j\leq p-1.
	\end{cases}
	$$
	Since $\operatorname{pdeg}\theta_0=0$, we have
	$$
	\begin{aligned}
		\operatorname{pdeg}\theta_0
		+
		\sum_{j=1}^{\ell-1}
		\operatorname{pdeg}\widetilde{\varphi}_j
		&=
		(\ell+q-p-2)(\ell-1)
		+
		(p-q+1)\ell\\
		&=
		(\ell-1)^2+p-q+1\\
		&=
		\bigl|\mathcal A[p,q]\bigr|-1.
	\end{aligned}
	$$
	
	If $(p,q)=(\ell,1)$, then
	$
	\operatorname{pdeg}\widetilde{\varphi}_j
	=
	\ell$
	for
	$1\leq j\leq\ell-1,
	$
	and hence
	$$
	\operatorname{pdeg}\theta_0
	+
	\sum_{j=1}^{\ell-1}
	\operatorname{pdeg}\widetilde{\varphi}_j
	=
	\ell(\ell-1)
	=
	\bigl|\mathcal A[\ell,1]\bigr|-1.
	$$
	
	The assertion now follows from 	Propositions~\ref{prop:membership-Apq} and
	\ref{prop:varphi-linearly-independent}, Saito's criterion (Theorem~\ref{thm:Saito}),
	and the direct-sum decomposition in Section~2.2.

\end{proof}

\subsection{The Shi arrangement as a boundary case}

We now show that, in the Shi boundary case, the unified construction
recovers the Bernoulli basis of Suyama and Terao.
We first recall the basis constructed by Suyama and Terao.
\begin{thm}[Suyama--Terao {\cite[Theorem~3.5]{ST2012}}]
	\label{thm:ST-Shi-basis}
	For $1\leq j\leq\ell-1$, define
	$$
	\begin{aligned}
		\psi_j
		:={}&
		(x_j-x_{j+1}-z)
		\sum_{i=1}^{\ell}
		\sum_{k_1=0}^{j-1}
		\sum_{k_2=0}^{\ell-j-1}
		(-1)^{k_1+k_2}
		I_{[1,j-1]}^{\,j-k_1-1}
		I_{[j+2,\ell]}^{\,\ell-j-k_2-1}
		\overline{B}_{k_1,k_2}(x_i,z)\,
		\partial_i,
	\end{aligned}
	$$
	Here $I_{[u,v]}^k$ denotes the elementary symmetric polynomial of
	degree $k$ in $x_u,\ldots,x_v$, with
	$
	I_{[u,v]}^0=1,$
	$I_{[u,v]}^k=0$
	if $k<0$ or $k>v-u+1$,
	where $u=v+1$ corresponds to the empty set of variables.	Then
	$
	\theta_0,
	\theta_E,
	\psi_1,
	\ldots,
	\psi_{\ell-1}
	$
	form a homogeneous $S_z$-basis of
	$
	D\bigl(\mathbf c(\operatorname{Shi}(\ell))\bigr).
	$
	Consequently,
	$$
	\exp\bigl(\mathbf c(\operatorname{Shi}(\ell))\bigr)
	=
	\bigl(0,1,\ell^{\ell-1}\bigr).
	$$
\end{thm}

We now specialize the unified construction to
$
(p,q)=(\ell,1).
$
For $1\leq j\leq\ell-1$, we have
$
a_j=1,
b_j=\ell,
$
and for $1\leq i\leq\ell$,
$
\nu_{j,i}=x_i.
$
Moreover, since $p=\ell$ and $j\leq\ell-1$, the exceptional case
$j=p$ in Definition~\ref{unified-construction} does not occur.
Therefore,
$$
R_j(t)
=
\lambda_j
\Lambda_1^{j-1}(t)
\Lambda_{j+2}^{\ell}(t-1),
$$
and the corresponding polynomial vector fields become
$$
\varphi_j
=
\lambda_j
\sum_{i=1}^{\ell}
\left\{
\sum_0^{x_i}
\Lambda_1^{j-1}(t)
\Lambda_{j+2}^{\ell}(t-1)\,\Delta t
\right\}
\partial_i,
\quad
1\leq j\leq\ell-1.
$$

\begin{proposition}\label{prop:Shi-identification}
	For $1\leq j\leq\ell-1$, we have
	$
	\widetilde{\varphi}_j=\psi_j.
	$
\end{proposition}

\begin{proof}
	By the definition of the elementary symmetric polynomials,
	$$
	\Lambda_1^{j-1}(t)
	=
	\sum_{k_1=0}^{j-1}
	(-1)^{k_1}
	I_{[1,j-1]}^{\,j-k_1-1}
	(t+1)^{k_1},
	$$
	and
	$$
	\Lambda_{j+2}^{\ell}(t-1)
	=
	\sum_{k_2=0}^{\ell-j-1}
	(-1)^{k_2}
	I_{[j+2,\ell]}^{\,\ell-j-k_2-1}
	t^{k_2}.
	$$
	Substituting these expansions into the definition of $\varphi_j$
	and using the linearity of discrete integration, we obtain
	$$
	\begin{aligned}
		\varphi_j
		={}&
		\lambda_j
		\sum_{i=1}^{\ell}
		\sum_{k_1=0}^{j-1}
		\sum_{k_2=0}^{\ell-j-1}
		(-1)^{k_1+k_2}
		I_{[1,j-1]}^{\,j-k_1-1}
		I_{[j+2,\ell]}^{\,\ell-j-k_2-1}
		\left\{
		\sum_0^{x_i}
		(t+1)^{k_1}t^{k_2}\,\Delta t
		\right\}
		\partial_i.
	\end{aligned}
	$$
	By the defining property of the polynomials $B_{m,n}$,
	$$
	\sum_0^{x_i}
	(t+1)^{k_1}t^{k_2}\,\Delta t
	=
	B_{k_1,k_2}(x_i).
	$$
	Hence,
	$$
	\begin{aligned}
		\varphi_j
		={}&
		\lambda_j
		\sum_{i=1}^{\ell}
		\sum_{k_1=0}^{j-1}
		\sum_{k_2=0}^{\ell-j-1}
		(-1)^{k_1+k_2}
		I_{[1,j-1]}^{\,j-k_1-1}
		I_{[j+2,\ell]}^{\,\ell-j-k_2-1}
		B_{k_1,k_2}(x_i)\,
		\partial_i.
	\end{aligned}
	$$
	
	For each pair $(k_1,k_2)$ occurring above, the corresponding
	coefficient has degree
	$$
	1+(j-k_1-1)+(\ell-j-k_2-1)+(k_1+k_2+1)
	=
	\ell.
	$$
	Furthermore, $\lambda_j=x_j-x_{j+1}-1$ homogenizes to
	$
	x_j-x_{j+1}-z,
	$
	whereas $B_{k_1,k_2}(x_i)$ homogenizes to
	$
	\overline{B}_{k_1,k_2}(x_i,z).
	$
	Therefore, homogenizing the preceding identity gives
	$$
	\begin{aligned}
		\widetilde{\varphi}_j
		={}&
		(x_j-x_{j+1}-z)
		\sum_{i=1}^{\ell}
		\sum_{k_1=0}^{j-1}
		\sum_{k_2=0}^{\ell-j-1}
		(-1)^{k_1+k_2}
		I_{[1,j-1]}^{\,j-k_1-1}
		I_{[j+2,\ell]}^{\,\ell-j-k_2-1}
		\overline{B}_{k_1,k_2}(x_i,z)\,
		\partial_i
		=
		\psi_j.
	\end{aligned}
	$$
\end{proof}

 \section{Essentialization and simple-root divisibility}
 \label{sec:essentialization}
 
 Motivated by the simple-root basis minus (SRB$^-$) of Abe and Terao
 \cite{AT2015}, we examine the uniqueness of our basis elements under
 simple-root divisibility. Set
 \[
 u:=\frac{1}{\ell}\sum_{i=1}^{\ell}x_i,
 \qquad H:=\ker(u),
 \qquad R:=\operatorname{Sym}(H^*)[z],
 \]
 and let $\mathcal A^{\mathrm{ess}}[p,q]$ be the essentialization of
 $\mathcal A[p,q]$ on $H\oplus\mathbb K$. Since all defining forms are
 independent of $u$, we have $S_z\simeq R[u]$, $\theta_0=\partial_u$, and
 \[
 D_0(\mathcal A[p,q])
 =S_z\theta_0\oplus
 \bigl(S_z\otimes_R D_0(\mathcal A^{\mathrm{ess}}[p,q])\bigr).
 \]
 Hence Theorem~\ref{thm:basis-Apq} gives a homogeneous $R$-basis
 \[
 \phi_j^{\mathrm{ess}}
 :=\left.(\widetilde\phi_j-\widetilde\phi_j(u)\theta_0)
 \right|_{u=0},\qquad 1\le j\le\ell-1,
 \]
 of $D_0(\mathcal A^{\mathrm{ess}}[p,q])$, with
 $d_j:=\operatorname{pdeg}\phi_j^{\mathrm{ess}}
 =\operatorname{pdeg}\widetilde\phi_j$.
 For $j\ne p$, the construction in Section~\ref{sec:unified-construction}
 also gives $\widetilde\lambda_j\mid\phi_j^{\mathrm{ess}}$, where
 $\widetilde\lambda_j:=x_j-x_{j+1}-z$ and divisibility is understood
 coefficientwise.
 
 For $1\le j\le\ell-1$ with $j\ne p$, put
 \[
 \mathcal U_j^{\mathrm{ess}}[p,q]
 :=\{\delta\in D_0(\mathcal A^{\mathrm{ess}}[p,q])_{d_j}:
 \widetilde\lambda_j\mid\delta\}.
 \]
 Thus uniqueness up to a nonzero scalar is equivalent to
 $\mathcal U_j^{\mathrm{ess}}[p,q]=\mathbb K\phi_j^{\mathrm{ess}}$.
 Write $R_m$ for the homogeneous component of $R$ of degree $m$.
 
 \begin{proposition}\label{prop:sr-uniqueness}
 	For every $1\le j\le\ell-1$ with $j\ne p$,
 	\begin{equation}\label{eq:sr-decomposition}
 		\mathcal U_j^{\mathrm{ess}}[p,q]
 		=\mathbb K\phi_j^{\mathrm{ess}}
 		\oplus\bigoplus_{\substack{k\ne j\\d_k<d_j}}
 		\widetilde\lambda_j R_{d_j-d_k-1}\phi_k^{\mathrm{ess}}.
 	\end{equation}
 	Consequently, uniqueness holds if and only if
 	$d_j=\min_{1\le k\le\ell-1}d_k$.
 	
 	In the Shi boundary case $(p,q)=(\ell,1)$, uniqueness holds for all
 	$1\le j\le\ell-1$. If $2\le q\le p+1\le\ell$, then, for
 	$j\in\{1,\ldots,\ell-1\}\setminus\{p\}$,
 	\begin{equation}\label{eq:sr-dimensions}
 		\dim_{\mathbb K}\mathcal U_j^{\mathrm{ess}}[p,q]
 		=\begin{cases}
 			1,&1\le j\le q-2\ \text{or}\ p+1\le j\le\ell-1,\\[2pt]
 			\ell+q-p-1,&q-1\le j\le p-1.
 		\end{cases}
 	\end{equation}
 	In particular, uniqueness fails precisely when $q-1\le j\le p-1$.
 \end{proposition}
 
 \begin{proof}
 	Choose linear coordinates on $H$, and let $M$ be the coefficient matrix
 	of $\phi_1^{\mathrm{ess}},\ldots,\phi_{\ell-1}^{\mathrm{ess}}$.
 	Writing $Q(\mathcal A^{\mathrm{ess}}[p,q])=zQ_0$, Saito's criterion
 	applied to the Euler derivation and this basis gives
 	$\det M=cQ_0$ for some $c\in\mathbb K^\times$.
 	For $j\ne p$, write $\phi_j^{\mathrm{ess}}=
 	\widetilde\lambda_j\xi_j$. Replacing the $j$th column of $M$
 	by that of $\xi_j$ yields determinant $cQ_0/\widetilde\lambda_j$.
 	Since $Q_0$ is reduced, this determinant is nonzero modulo
 	$\widetilde\lambda_j$. As $R/(\widetilde\lambda_j)$ is a domain,
 	the images of $\phi_k^{\mathrm{ess}}$ ($k\ne j$) are linearly
 	independent over this quotient.
 	
 	For $\delta\in\mathcal U_j^{\mathrm{ess}}[p,q]$, write uniquely
 	$\delta=\sum_{k=1}^{\ell-1}f_k\phi_k^{\mathrm{ess}}$,
 	where each nonzero $f_k$ has degree $d_j-d_k$.
 	Reduction modulo $\widetilde\lambda_j$ forces
 	$\widetilde\lambda_j\mid f_k$ for $k\ne j$, while
 	$f_j\in\mathbb K$. Comparing degrees gives
 	\eqref{eq:sr-decomposition} and the uniqueness criterion.

For $(p,q)=(\ell,1)$, all $d_k=\ell$.
Otherwise, Theorem~3.5 gives $d_k=\ell-1$ if
$1\le k\le q-2$ or $p\le k\le\ell-1$,
and $d_k=\ell$ if $q-1\le k\le p-1$.
There are $\ell+q-p-2$ indices of degree $\ell-1$;
hence \eqref{eq:sr-decomposition} yields
\eqref{eq:sr-dimensions}.

 \end{proof}
 
 The failure of uniqueness is explicit: for $q-1\le j\le p-1$,
 $\phi_j^{\mathrm{ess}}+c\widetilde\lambda_j\phi_p^{\mathrm{ess}}$
 lies in $\mathcal U_j^{\mathrm{ess}}[p,q]$ for every $c\in\mathbb K$.
 For $c\ne0$ it is not a scalar multiple of $\phi_j^{\mathrm{ess}}$,
 and it may replace $\phi_j^{\mathrm{ess}}$ in the homogeneous $R$-basis.



\end{document}